\documentclass[11pt]{article}
\usepackage[margin=1in]{geometry}
\usepackage{amsmath,amssymb,amsthm}
\usepackage{tikz}
\usepackage[hidelinks]{hyperref}
\newtheorem{theorem}{Theorem}[section]
\newtheorem{corollary}[theorem]{Corollary}
\newtheorem{lemma}[theorem]{Lemma}
\newtheorem{proposition}[theorem]{Proposition}
\newtheorem{observation}[theorem]{Observation}
\newtheorem{problem}[theorem]{Problem}
\newcommand{\ceil}[1]{\left\lceil #1\right\rceil}
\newcommand{\floor}[1]{\left\lfloor #1\right\rfloor}
\title{Removable matchings in cubic graphs}
\author{Hojin Chu\thanks{School of Computational Sciences, Korea Institute for Advanced Study (KIAS), 85 Hoegiro, Dongdaemun-gu, Seoul 02455, Republic of Korea.
E-mail: \texttt{hojinchu@kias.re.kr}.
Supported by a KIAS Individual Grant (CG101801) at Korea Institute for Advanced Study.}
\and Shinya Fujita\thanks{School of Data Science, Yokohama City University, 22-2 Seto, Kanazawa-ku, Yokohama 236-0027, Japan.
E-mail: \texttt{fujita@yokohama-cu.ac.jp}.
Supported by JSPS KAKENHI (23K03202).}}
\date{}
\begin{document}
\maketitle

\begin{abstract}
A matching $M$ in a graph $G$ is $k$-removable if $G-M$ is $k$-connected.
For each $k\in\{1,2\}$, we prove that every $k$-connected cubic graph of order $n$ has a $k$-removable matching of size at least $\ceil{\frac{n+2}{3}}$ avoiding any prescribed edge.
The bound is attained at every even order $n\ge4$ for both values of $k$.
For $k=1$ and $n\ge10$, it follows that every prescribed edge belongs to a spanning tree with at most $\floor{\frac{n+2}{6}}$ leaves.
The result for $k=2$ is equivalent to the existence of a $2$-edge-connected spanning subgraph containing the prescribed edge and having at most $\floor{\frac{7n-4}{6}}$ edges.
\end{abstract}

%Keywords: removable matching, cubic graph, graph connectivity, minimum-leaf spanning tree, 2-edge-connected spanning subgraph

\section{Introduction}

A Hamilton cycle in a cubic graph is precisely the complement of a perfect matching whose deletion preserves connectivity.
The Petersen graph is one of many cubic graphs with no Hamilton cycle.
How large a matching can we always delete while preserving connectivity or even $2$-connectivity?
The sharp lower bound is the same in both cases even when the matching must avoid a prescribed edge.

Unless stated otherwise, all graphs are finite, simple, and undirected.
For $F\subseteq E(G)$, we write $G-F$ for the graph obtained from $G$ by deleting the edges in $F$.
A matching $M$ of a $k$-connected graph $G$ is \emph{$k$-removable} if $G-M$ is $k$-connected.
We call a $1$-removable matching \emph{removable}.

Removable matchings extend a classical theme on removable edges.
Halin~\cite{Halin69} proved that every $k$-connected graph with minimum degree at least $k+1$ has an edge whose deletion preserves $k$-connectivity.
Li, Zhou, Fujita, and Mao~\cite{LiZhouFujitaMao26} extended this result to matchings of size two except for cycles when $k=1$.
Chu~\cite{ChuHalin26} determined the sharp minimum degree condition for a $k$-removable matching of prescribed size.
Hwang and Kim~\cite{HwangKim26} showed that among $2$-connected graphs of order at least six and minimum degree at least three, the wheels are exactly those with no $2$-removable matching of size three.
Here we fix the degree at three and seek sharp bounds in terms of the order.

For $k=1$, spanning trees with few leaves provide large removable matchings.
Salamon and Wiener~\cite{SalamonWiener08} bounded the minimum number of leaves in a spanning tree of a connected cubic graph.
Goedgebeur, Ozeki, Van Cleemput, and Wiener~\cite{GoedgebeurEtAl19} improved this bound and confirmed a conjecture of Ghasemian Zoeram and Yaqubi~\cite{ZoeramYaqubi17} for graphs of order at least ten.
Their leaf bound yields a removable matching of size at least $\ceil{\frac{n+2}{3}}$ in every connected cubic graph of order $n\ge10$.
We show that a matching of this size can be chosen to avoid any prescribed edge.

For $k=2$, the complement of a largest $2$-removable matching avoiding a prescribed edge is a smallest $2$-edge-connected spanning subgraph containing that edge. %, by Lemma~\ref{lem:subcubic-core}.
Boyd, Iwata, and Takazawa~\cite{BoydIwataTakazawa13} showed that every $3$-edge-connected cubic graph of order $n$ has a $2$-edge-connected spanning subgraph with at most $\max\{n,\frac{6n}{5}-1\}$ edges.
Takazawa~\cite{Takazawa16} improved the bound to $\frac{7n}{6}-1$ for bipartite graphs in this class.
Boyd, Fu, and Sun~\cite{BoydFuSun16} studied this problem for bridgeless cubic graphs with the additional requirement that the spanning subgraph contain a prescribed set of edges.

The same sharp lower bound holds for both connectivity requirements.

\begin{theorem}\label{thm:main}
Let $k\in\{1,2\}$ and let $G$ be a $k$-connected cubic graph of order $n$.
For every $f\in E(G)$, there is a $k$-removable matching $M\subseteq E(G)\setminus\{f\}$ of size at least $\ceil{\frac{n+2}{3}}$.
\end{theorem}

When we split $G$ along a $2$-edge-cut in the proof for $k=2$, we add an edge to each part.
Requiring each matching to avoid the edge added to its part allows us to combine the two matchings in $G$.

For each $k$, the bound is attained at every even order $n\ge4$.
The empty matching is the only $3$-removable matching in a $3$-connected cubic graph because deleting any edge leaves its ends with degree two.

Proposition~\ref{prop:prescribed-leaves} in Section~\ref{sec:one-removable} relates the maximum size of a removable matching avoiding $f$ to the minimum number of leaves in a spanning tree containing $f$.
For $k=1$, Theorem~\ref{thm:main} and this relation give the following prescribed-edge version of the leaf bound of Goedgebeur et al.~\cite{GoedgebeurEtAl19}.

\begin{corollary}\label{cor:prescribed-leaves}
Let $G$ be a connected cubic graph of order $n\ge10$.
Every edge of $G$ belongs to a spanning tree with at most $\floor{\frac{n+2}{6}}$ leaves.
\end{corollary}

For $k=2$, Theorem~\ref{thm:main} has the following equivalent form.

\begin{corollary}\label{cor:2ec}
Let $G$ be a $2$-connected cubic graph of order $n$.
Every edge of $G$ belongs to a $2$-edge-connected spanning subgraph with at most $\floor{\frac{7n-4}{6}}$ edges.
\end{corollary}

Legault~\cite{Legault17} obtained the upper bound $\frac{7n}{6}$ for $3$-edge-connected cubic graphs.
Corollary~\ref{cor:2ec} also covers graphs with $2$-edge-cuts and retains any prescribed edge.
Its bound is one less than $\floor{\frac{7n}{6}}$ when $n\equiv0,2\pmod6$ and equals it when $n\equiv4\pmod6$.
The examples of Sun~\cite{Sun13} attain the bound in Corollary~\ref{cor:2ec} for infinitely many orders.

The paper is organized as follows.
In Section~\ref{sec:preliminaries} we give extremal examples and prove two auxiliary lemmas.
In Section~\ref{sec:one-removable} we prove Theorem~\ref{thm:main} for $k=1$ using spanning trees with few leaves and a decomposition along bridges.
In Section~\ref{sec:two-removable} we prove Theorem~\ref{thm:main} for $k=2$ by decomposing along $2$- and $3$-edge-cuts and reducing essentially $4$-edge-connected graphs.
In Section~\ref{sec:concluding} we discuss $1$-removable matchings in $2$- and $3$-connected cubic graphs.
We also ask whether $3$-connectivity improves the coefficient $\frac{1}{3}$ for $2$-removable matchings.

\section{Preliminaries}\label{sec:preliminaries}

\subsection{Extremal examples}\label{subsec:sharpness}

We construct extremal examples showing that the bound in Theorem~\ref{thm:main} is best possible for every even order $n\ge4$.
The theorem provides the lower bounds, so it suffices to prove the matching upper bounds.

\begin{figure}[htbp]
\centering
\begin{tikzpicture}[
x=1cm,y=1cm,
vertex/.style={circle,fill=black,inner sep=1.7pt},
retained/.style={line width=0.9pt},
removed/.style={densely dashed,line width=0.9pt},
piece/.style={draw=black!45,fill=black!4,line width=0.5pt},
every node/.style={font=\small}
]
\foreach \i/\cx/\cy in {1/0.65/1.55,2/0.65/-1.55,3/5.65/1.55,4/5.65/-1.55}{
\draw[piece] (\cx,\cy) ellipse [x radius=1cm,y radius=0.8cm];
\node at (\cx,\cy) {$\widehat B_{x_{\i}}$};
}
\coordinate (vone) at (2.5,0);
\coordinate (vtwo) at (3.8,0);
\coordinate (xone) at (1.35,1);
\coordinate (xtwo) at (1.35,-1);
\coordinate (xthree) at (4.95,1);
\coordinate (xfour) at (4.95,-1);
\draw[retained] (xone)--(vone)--(xtwo);
\draw[retained] (xthree)--(vtwo)--(xfour);
\draw[retained] (vone)--node[above] {$T$} (vtwo);
\foreach \p in {vone,vtwo,xone,xtwo,xthree,xfour}
\node[vertex] at (\p) {};
\node[above right] at (xone) {$x_1$};
\node[below right] at (xtwo) {$x_2$};
\node[above left] at (xthree) {$x_3$};
\node[below left] at (xfour) {$x_4$};
\node at (3.15,-2.8) {(a) The construction for $s=2$.};

\begin{scope}[xshift=9cm]
\coordinate (x) at (0,0);
\coordinate (a) at (0.8,1.15);
\coordinate (b) at (2.4,1.15);
\coordinate (c) at (2.4,-1.15);
\coordinate (d) at (0.8,-1.15);
\draw[retained] (-1.1,0)--node[above] {to $T$} (x);
\draw[retained] (x)--(a)--(b)--(c)--(d)--cycle;
\draw[removed] (a)--(c) (b)--(d);
\foreach \p in {x,a,b,c,d}
\node[vertex] at (\p) {};
\node[below left] at (x) {$x$};
\node[above] at (a) {$a$};
\node[above] at (b) {$b$};
\node[right] at (c) {$c$};
\node[below] at (d) {$d$};
\node at (1.2,1.85) {$B_x=K_4$};
\draw[retained] (-0.1,-1.95)--(0.5,-1.95);
\node[right] at (0.6,-1.95) {subdivided $C_x$};
\draw[removed] (-0.1,-2.35)--(0.5,-2.35);
\node[right] at (0.6,-2.35) {$\{ac,bd\}$};
\node at (1.2,-2.8) {(b) One attached piece $\widehat B_x$.};
\end{scope}
\end{tikzpicture}
\caption{Panel (a) shows an extremal example for $k=1$ with $s=2$ and panel (b) shows one attached piece.
The solid edges in (b) show the subdivided cycle $C_x$ and the attachment to $T$.
Dashed edges are the remaining edges of $B_x$.}
\label{fig:sharp-construction}
\end{figure}
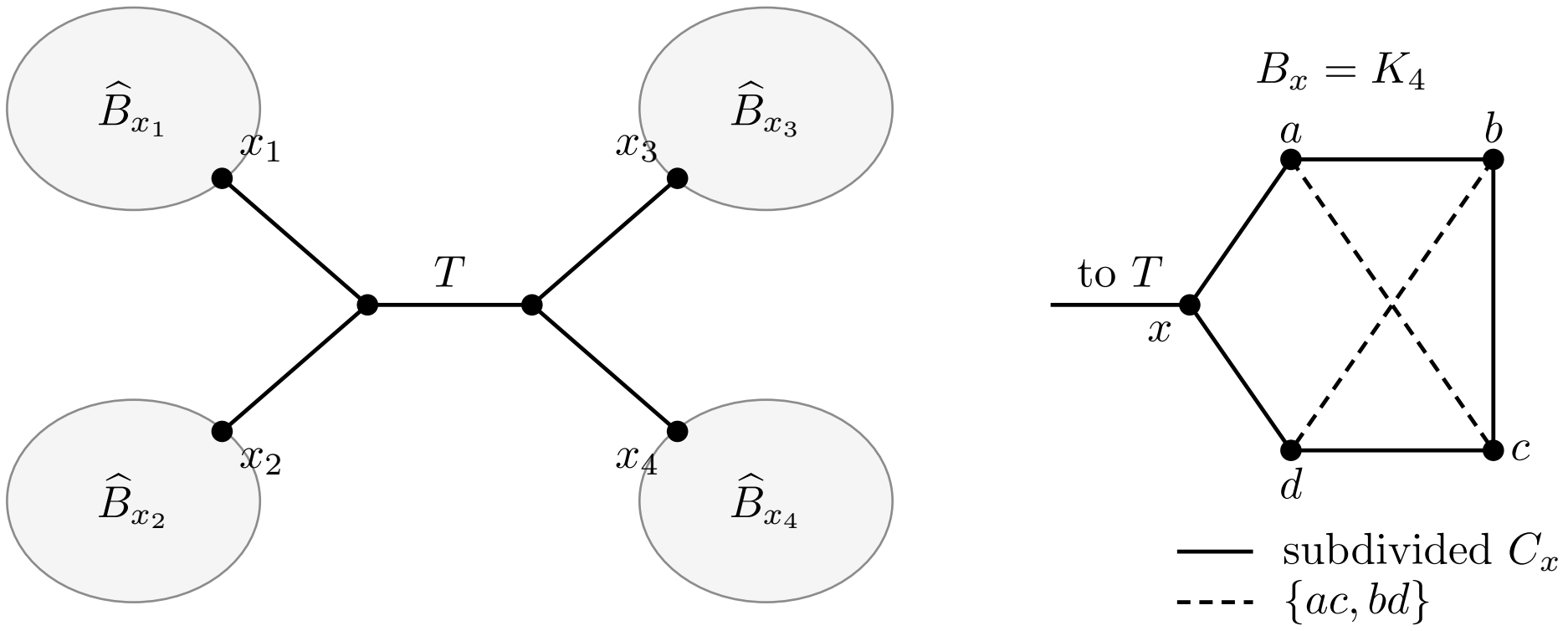

\begin{proposition}\label{prop:sharp}
For every even $n\ge4$, there is a connected cubic graph $G$ of order $n$ with the following property.
For every $f\in E(G)$, the largest removable matching avoiding $f$ has size exactly $\ceil{\frac{n+2}{3}}$.
\end{proposition}
\begin{proof}
For $n=4,6,8$, take $K_4$, the triangular prism, and the cube, respectively.
Every matching has size at most $\frac{n}{2}=\ceil{\frac{n+2}{3}}$.

For $n\ge10$, we construct a graph $G$ as follows.
Let $s\ge0$ and $d\in\{0,1,2\}$ be integers such that $n=6s+10+2d$.
Construct a tree $T$ from $K_2$ by adding two new neighbors to a leaf at each of $s$ steps.
Then $T$ has $s$ vertices of degree three and $s+2$ leaves.
Let $L(T)$ denote its leaf set.
For each leaf $x\in L(T)$, take a disjoint Hamiltonian cubic graph $B_x$ with a Hamilton cycle $C_x$.
Use $K_4$ at every leaf.
If $d=1$, replace one copy by the triangular prism.
If $d=2$, replace one copy by the cube.
We obtain $G$ by subdividing an edge of each $C_x$ and identifying the new vertex with $x$.
Let $\widehat B_x$ denote the attached piece.
See Figure~\ref{fig:sharp-construction}.
Then $G$ is a connected cubic graph with
\[
|V(G)|=s+\sum_{x\in L(T)}\bigl(|V(B_x)|+1\bigr)
=6s+10+2d=n.
\]

Fix $f\in E(G)$ and let $F$ be a removable matching avoiding $f$.
Every edge of $T$ is a bridge, so $F$ uses only edges inside the pieces.
Each $\widehat B_x$ has odd order $|V(B_x)|+1$, so
\[
|F|\le\sum_{x\in L(T)}\frac{|V(B_x)|}{2}=2s+4+d=\ceil{\frac{n+2}{3}}.
\]
\end{proof}

Sun~\cite{Sun13} gave examples attaining the $2$-removable matching bound for every prescribed edge for infinitely many $n\equiv2\pmod6$.
The following proposition covers every even order.

\begin{proposition}\label{prop:two-sharp}
For every even $n\ge4$, there is a $2$-connected cubic graph $G$ of order $n$ and an edge $f\in E(G)$ such that the largest $2$-removable matching avoiding $f$ has size exactly $\ceil{\frac{n+2}{3}}$.
When $n\equiv2\pmod6$, equality holds for every $f\in E(G)$.
\end{proposition}
\begin{proof}
For $n=4,6,8$, take $K_4$, $K_{3,3}$, and the cube, respectively.
Every matching has size at most $\frac{n}{2}=\ceil{\frac{n+2}{3}}$.
For $n=10$, take the Petersen graph.
For $n=12$, replace one vertex of the Petersen graph by a triangle.
These graphs are $2$-connected and non-Hamiltonian, so the upper bound $\frac{n}{2}-1=\ceil{\frac{n+2}{3}}$ follows from the Hamiltonicity characterization in the introduction.

For $n\ge14$, we construct a graph $G$ as follows.
Let $r\ge0$ and $d\in\{0,1,2\}$ be integers such that $n=14+12r+2d$ or $n=20+12r+2d$.
Start with disjoint copies of the Petersen graph and $K_4$ in the first case, and two Petersen graphs in the second.
Delete one edge from each copy and join their degree-two vertices in pairs.
Repeat the following operation $r$ times.
Subdivide the two edges most recently added by new vertices $x,y$.
Take a disjoint Petersen graph with an edge $uv$ deleted and add $xu,yv$.
Each step adds $12$ vertices.
Finally, subdivide the two edges most recently added $d$ times each.
If $d=1$, join the two new vertices.
If $d=2$, join the two vertices nearer the same Petersen copy and join the two farther vertices.
Then $G$ is a $2$-connected cubic graph of order $n$.

Initially the two added edges are the only connection between the two copies.
At each insertion two pairs join $\{x,y\}$ to the two previously joined subgraphs and the third pair $\{xu,yv\}$ joins $\{x,y\}$ to the new Petersen copy.
Both subdivided edges have an end in the same connected copy, so every other pair retains this separation property.
The final step replaces one pair by a chain of $d+1$ such pairs.
Deleting either edge of any such pair therefore makes the other a bridge.
Thus a $2$-removable matching uses only edges inside the copies and the $d$ edges added in the final step.
A $K_4$ copy contributes at most two matching edges and a Petersen copy at most four.
Indeed, five matching edges in a Petersen copy would cover all ten vertices, leaving a path between the two attachment vertices and possibly some cycles.
Since deleting the matching leaves $G$ connected, no such cycle could occur and the path would be spanning.
Restoring the original edge between the attachment vertices would then give a Hamilton cycle of the Petersen graph.
There are either $r+1$ Petersen copies and one $K_4$ copy or $r+2$ Petersen copies.
In either case the total contribution is at most $\frac{n-2d+4}{3}$.

Choose any $f\in E(G)$ if $d=0$.
Otherwise choose $f$ among the last $d$ added edges.
Every $2$-removable matching avoiding $f$ therefore has size at most
\[
 \frac{n-2d+4}{3}+\max\{0,d-1\}=\ceil{\frac{n+2}{3}}.
\]
\end{proof}

\subsection{Auxiliary lemmas}\label{subsec:lemmas}

A graph is \emph{subcubic} if its maximum degree is at most three.
To \emph{suppress} a vertex of degree two, delete it and add an edge joining its neighbors.

\begin{lemma}\label{lem:subcubic-core}
Let $H$ be a connected loopless subcubic multigraph of order at least three.
Then $H$ is $2$-connected if and only if it is bridgeless.
If $H$ is bridgeless and is not a cycle, suppressing its vertices of degree two results in a connected bridgeless loopless cubic multigraph.
\end{lemma}
\begin{proof}
A $2$-connected graph is bridgeless.
Suppose that $H$ is bridgeless and $v$ is a cut-vertex.
Each component of $H-v$ is joined to $v$ by at least two edges.
Thus $d_H(v)\ge4$, contradicting the assumption that $H$ is subcubic.

Suppose that $H$ is bridgeless and is not a cycle.
Every vertex has degree two or three.
The multigraph obtained by suppressing the vertices of degree two is connected, bridgeless, and cubic.
Bridgelessness also excludes loops because the remaining edge at a vertex with a loop would be a bridge.
\end{proof}

\begin{lemma}\label{lem:small-hamiltonian}
Let $G$ be a connected bridgeless cubic graph of order at most eight.
Then every edge of $G$ belongs to a Hamilton cycle.
\end{lemma}
\begin{proof}
If $G$ has order at most six, then $G$ is $K_4$, the triangular prism, or $K_{3,3}$.
The assertion is immediate for all three graphs.
Suppose that $G$ has order eight.
If $G$ has a $2$-edge-cut $S$, then the two components of $G-S$ are both isomorphic to $K_4$ minus an edge.
The assertion follows by joining spanning paths between their degree-two vertices with $S$.

Suppose that $G$ is $3$-edge-connected.
If $G$ contains a triangle, the graph obtained by contracting this triangle is the triangular prism or $K_{3,3}$.
Hamilton cycles of the contracted graph lift to $G$ by replacing the contracted vertex with a spanning path through the triangle.
These cycles cover every edge outside the triangle.
To include a triangle edge, choose a cycle through the external edge at its opposite vertex.

If $G$ is triangle-free, then it contains a $4$-cycle because girth at least five would require at least $1+3+6=10$ vertices.
The remaining four vertices form another $4$-cycle, and the edges between the cycles form a perfect matching.
Thus $G$ is the cube or the Wagner graph.
The Wagner graph is obtained from an $8$-cycle by joining opposite vertices.
Every edge of either graph belongs to a Hamilton cycle.
\end{proof}

\section{$1$-removable matchings}\label{sec:one-removable}

In this section we prove Theorem~\ref{thm:main} for $k=1$ and Corollary~\ref{cor:prescribed-leaves}.

\begin{observation}\label{obs:tree-matching}
Let $T$ be a spanning tree with $\ell$ leaves in a cubic graph $G$ of order $n$.
Then $G$ has a removable matching of size $\frac{n}{2}+1-\ell$ disjoint from $E(T)$.
\end{observation}
\begin{proof}
The graph $G-E(T)$ has maximum degree two, $\frac{n}{2}+1$ edges, and $\ell$ vertices of degree two.
Each nontrivial path component has one more edge than vertices of degree two, whereas a cycle component has equally many of each.
Thus $G-E(T)$ has exactly $\frac{n}{2}+1-\ell$ nontrivial path components.
One edge from each such component gives a matching whose deletion preserves $T$.
\end{proof}

We use the following result of Goedgebeur et al.~\cite{GoedgebeurEtAl19}.

\begin{lemma}[\cite{GoedgebeurEtAl19}]\label{lem:leaf-bound}
Every $2$-connected cubic graph of order $n\ge14$ has a spanning tree with at most $\frac{13n}{85}$ leaves.
\end{lemma}

\begin{lemma}\label{lem:one-subcubic}
Let $G$ be a connected bridgeless subcubic graph with $s$ vertices of degree three and let $f\in E(G)$.
Then $G$ has a removable matching of size at least $\ceil{\frac{s+2}{3}}$ avoiding $f$.
\end{lemma}
\begin{proof}
We use induction on $s$.
If $s=0$, then $G$ is a cycle and any edge other than $f$ suffices.
Now assume $s>0$ and suppress the vertices of degree two.
Lemma~\ref{lem:subcubic-core} gives a connected bridgeless loopless cubic multigraph $H$.
Each edge $e=uv$ of $H$ replaces a $(u,v)$-path $P_e$ in $G$.
Its internal vertices all have degree two in $G$.

We first consider the case where $H$ is simple.
Let $xy$ be the edge of $H$ with $f\in E(P_{xy})$.
If $s\le8$, Lemma~\ref{lem:small-hamiltonian} gives a Hamilton cycle $C$ of $H$ containing $xy$.
Choose one edge of $P_e$ for each $e\in E(H)\setminus E(C)$.
These edges form a matching of size $\frac{s}{2}\ge\ceil{\frac{s+2}{3}}$ avoiding $f$.
Its complement is connected because it consists of the subdivision of $C$ with the remaining path segments attached.

Assume $s\ge10$.
Joining $H-xy$ to a disjoint copy of $K_4-ab$ by $xa,yb$ yields a simple cubic graph $H'$ of order $s+4$.
Since $H'$ is connected and bridgeless, it is $2$-connected by Lemma~\ref{lem:subcubic-core}.
Lemma~\ref{lem:leaf-bound} and Observation~\ref{obs:tree-matching} give a removable matching $N'$ in $H'$ of size $\frac{s+4}{2}+1-\ell$ for some integer $\ell\le\frac{13(s+4)}{85}$.
The edges $xa,yb$ form a $2$-edge-cut, so $N'$ contains at most one of them.
If it contains one, at most one further edge of $N'$ lies inside the copy.
Let $N=N'\cap E(H-xy)$, so $|N|\ge|N'|-2$.
Rerouting paths through the added copy along $xy$ shows that $H-N$ is connected.
Since $6\ell<s+4$ and $s$ is even, $|N|\ge\frac{s}{2}+1-\ell\ge\frac{s+2}{3}$.
Choose one edge of $P_e$ for each $e\in N$ to form a matching in $G$ of the same size avoiding $f$.
Its complement is connected because every remaining path segment meets the subdivision of $H-N$.

We now suppose that $H$ has parallel edges joining $u,v$.
If $H$ has order two, at least two of the three $(u,v)$-paths in $G$ have length at least two.
Take the edge at $u$ from one of these paths and the edge at $v$ from the other.
They form a removable matching of size two.
Interchanging $u$ and $v$ gives a second removable matching that shares no edge with the first.
At least one of the two matchings avoids $f$.

Assume $|V(H)|>2$.
Let $P_1,P_2$ correspond to the two parallel edges with $P_1$ of length at least two.
Let $P_a$ and $P_b$ correspond to the third edges $ua$ and $vb$.
Since $H$ is bridgeless, $a,b\notin\{u,v\}$ and $a\ne b$.
Let $Q=P_1\cup P_2\cup P_a\cup P_b$.
Replace $Q$ in $G$ with a path $a-z-b$ through a new vertex $z$ to obtain $G'$.
There is an $(a,b)$-path outside $Q$ because $G$ is bridgeless.
Rerouting cycles through $a-z-b$ implies that $G'$ is connected and bridgeless.
It is also simple and has $s-2$ vertices of degree three.

If $f\in E(Q)$, interchange $u$ with $v$ and $a$ with $b$ if necessary so that neither the edge of $P_b$ at $b$ nor the edge of $P_1$ at $u$ is $f$.
Apply the induction hypothesis to $G'$ with prescribed edge $f$ if $f\notin E(Q)$ and $az$ otherwise.
This gives a removable matching $N$ of size at least $\ceil{\frac{s}{3}}$ avoiding the prescribed edge.
If $wz\in N$ for $w\in\{a,b\}$, replace it by the edge of $P_w$ at $w$ and the end edge of $P_1$ disjoint from $P_w$.
These edges are disjoint and meet $G'-z$ only at $w$, which is unmatched in $N\setminus\{wz\}$.
Since $z$ is a leaf of $G'-N$ and the remaining part of $Q-w$ is connected to the other end of $a-z-b$, the complement remains connected.
The added edges avoid $f$.
If $f\in E(Q)$, then $az\notin N$ and hence $w=b$.
If $N$ contains neither $az$ nor $bz$, add an edge of $P_1\cup P_2$ other than $f$.
This edge has both ends outside $G'$ and its deletion leaves $Q$ connected.
In either case we obtain a removable matching of size $|N|+1\ge\ceil{\frac{s+2}{3}}$ avoiding $f$.
\end{proof}

\begin{proof}[Proof of Theorem~\ref{thm:main} for $k=1$]
Let $G'$ be the graph obtained from $G$ by deleting all the bridges.
Let $H_1,\ldots,H_b$ be the nontrivial components of $G'$ and let $r$ be the number of isolated vertices.
Each $H_i$ is bridgeless because every edge of $G'$ lies on a cycle.
Let $s_i$ count the vertices of degree three in $H_i$ and $t_i$ those of degree two.
Contracting each $H_i$ in $G$ gives a tree with degrees $t_1,\ldots,t_b$ and $r$ other vertices of degree three.
Then $\sum t_i+3r=2(b+r-1)$.
Since $n=\sum(s_i+t_i)+r$, we have $\sum(s_i+2)=n+2$.
Apply Lemma~\ref{lem:one-subcubic} to each $H_i$ with $f$ as the prescribed edge whenever $f\in E(H_i)$.
The union of the resulting matchings avoids $f$ and is a removable matching in $G$ of size at least $\sum\ceil{\frac{s_i+2}{3}}\ge\ceil{\frac{n+2}{3}}$.
\end{proof}

\begin{proposition}\label{prop:prescribed-leaves}
Let $f$ be an edge of a connected cubic graph $G$ of order $n$.
Let $\ell_f$ be the minimum number of leaves in a spanning tree containing $f$.
The largest removable matching avoiding $f$ has size $\frac{n}{2}$ if $f$ lies on a Hamilton cycle and $\frac{n}{2}+1-\ell_f$ otherwise.
\end{proposition}
\begin{proof}
The edges outside a Hamilton cycle through $f$ form a perfect matching avoiding $f$.
Suppose that no such cycle exists.
Applying Observation~\ref{obs:tree-matching} to a spanning tree containing $f$ with $\ell_f$ leaves gives the lower bound.

Let $M$ be a removable matching avoiding $f$ and put $H=G-M$.
Choose a spanning tree $T$ of $H$ with as few leaves as possible subject to containing $f$.
It suffices to show that $T$ has at most $\frac{n}{2}+1-|M|$ leaves.
If $T$ is a path, this follows from $|M|\le\frac{n}{2}-1$ because a perfect $M$ would leave a Hamilton cycle through $f$.
We may therefore assume that $T$ has at least three leaves.
Suppose that two leaves $x,y$ of $T$ are adjacent in $H$.
The $(x,y)$-path in $T$ contains a vertex $v$ of degree three in $T$.
Choose an edge $e\ne f$ from the two path edges incident with $v$.
Adding $xy$ removes both $x$ and $y$ from the leaf set.
Deleting $e$ creates at most one leaf since $v$ has degree two in $T+xy-e$.
Thus $T+xy-e$ contains $f$ and has fewer leaves than $T$, a contradiction.
Thus no two leaves of $T$ are adjacent in $H$.
Each leaf is incident with an edge of $H$ outside $T$ because $H$ has minimum degree at least two.
These edges are distinct.
Therefore $T$ has at most $|E(H)|-|E(T)|=\frac{3n}{2}-|M|-(n-1)=\frac{n}{2}+1-|M|$ leaves.
\end{proof}

\begin{proof}[Proof of Corollary~\ref{cor:prescribed-leaves}]
Fix $f\in E(G)$ and let $\ell_f$ be the minimum number of leaves in a spanning tree containing $f$.
If $f$ lies on a Hamilton cycle, deleting another edge of the cycle gives $\ell_f=2\le\floor{\frac{n+2}{6}}$ since $n\ge10$.
Otherwise Theorem~\ref{thm:main} and Proposition~\ref{prop:prescribed-leaves} give $\ell_f\le\frac{n}{2}+1-\ceil{\frac{n+2}{3}}=\floor{\frac{n+2}{6}}$.
\end{proof}

\section{$2$-removable matchings}\label{sec:two-removable}

In this section we prove Theorem~\ref{thm:main} for $k=2$ and Corollary~\ref{cor:2ec}.
By Lemma~\ref{lem:subcubic-core}, it suffices to find a matching $M$ avoiding $f$ such that $G-M$ is connected and bridgeless.
In Lemma~\ref{lem:protected-profile}, we use induction on the order to prove a stronger statement for cubic multigraphs with a prescribed set of edges.
Splitting along a $2$-edge-cut may create parallel edges.
Across a $3$-edge-cut one matching may force the other to avoid several edges.
The main case is an essentially $4$-edge-connected cubic graph with one prescribed edge.
We choose each reduction to limit the number of edges the matching must avoid.
We then find a matching in the reduced graph by averaging and add one edge to it for every two vertices we restore.

\subsection{Reductions and averaging}\label{subsec:reductions}

Let $G$ be a cubic multigraph and let $F\subseteq E(G)$ be the set of edges that the matching must avoid.
We call the edges in $F$ \emph{protected}.
A vertex is \emph{$F$-free} if it is incident with no edge of $F$.
A matching $M$ of $G$ is \emph{$F$-admissible} if $M\cap F=\varnothing$ and $G-M$ is connected and bridgeless.

Let $D$ be a matching of $G$ such that each component of $G-D$ contains a vertex of degree three.
The \emph{$D$-reduction} of $G$ is obtained by deleting $D$ and suppressing the ends of $D$.
A \emph{shortcut} is an edge of the resulting graph that replaces a path of length at least two in $G-D$ when its internal vertices are suppressed.
Every other edge of the $D$-reduction is an edge of $G$ incident with no end of $D$.
Starting from $(G,F)$, we either delete a matching and suppress its ends or contract a triangle at each step.
In either case we specify the edges to avoid in the new graph.
Let $H$ be the resulting cubic multigraph and $P\subseteq E(H)$ its set of protected edges.
We call $(H,P)$ a \emph{reduction of $(G,F)$ of depth $r$} if $|V(H)|=|V(G)|-2r$ and every $P$-admissible matching $N$ of $H$ yields an $F$-admissible matching of $G$ of size $|N|+r$.
Taking no steps gives $(G,F)$ at depth zero.

\begin{observation}\label{obs:pair-lift}
Let $G$ be a cubic multigraph and let $F\subseteq E(G)$.
Suppose that $D$ is a matching of $G$ avoiding $F$ and that the $D$-reduction $H$ is a loopless cubic multigraph.
Let $P$ consist of the shortcuts of $H$ and the edges of $F$ that remain in $H$.
Then $(H,P)$ is a reduction of $(G,F)$ of depth $|D|$.
\end{observation}
\begin{proof}
Let $N$ be a $P$-admissible matching of $H$.
Since $N$ contains no shortcut, it consists of edges of $G$ incident with no end of $D$.
Thus $N\cup D$ is a matching of $G$ avoiding $F$.
The graph $G-(N\cup D)$ is connected and bridgeless since it is a subdivision of $H-N$.
\end{proof}

For a multigraph $G$ and $X\subseteq V(G)$, let $\delta_G(X)$ denote the set of edges with exactly one end in $X$ and write $d_G(X)=|\delta_G(X)|$.

A $3$-edge-connected cubic multigraph of order at least four is simple since two parallel edges and their ends would give a cut of size at most two.
A $3$-edge-cut $S$ of a $3$-edge-connected graph $G$ is \emph{essential} if both components of $G-S$ have at least two vertices.
A cubic graph is \emph{essentially $4$-edge-connected} if it is $3$-edge-connected and has no essential $3$-edge-cut.
Equivalently, $d_G(X)\ge4$ whenever $X$ and $V(G)\setminus X$ have at least two vertices each.
Such a graph of order at least six is triangle-free since the three edges leaving a triangle would form an essential $3$-edge-cut.

We give a direct proof of the following reduction used by Legault~\cite{Legault17}.
% In arXiv:1706.01609v1, Lemma 1 (PDF p. 3) excludes the set $\{u,v\}$, but its complement defines the same cut.
% In Case 1 of the proof of Theorem 1 (PDF p. 10), Legault explicitly excludes the cut $\delta_G(\{u,v\})$ and uses the two reductions below.

\begin{lemma}[\cite{Legault17}]\label{lem:opposite-pairs}
Let $G$ be an essentially $4$-edge-connected cubic graph of order $n\ge8$ and let $uv\in E(G)$.
The four edges adjacent to $uv$ can be partitioned into two matchings of size two such that the reduction by either matching is simple and $3$-edge-connected.
Each reduction has at most three shortcuts, one of which replaces a path containing $uv$.
\end{lemma}
\begin{proof}
Let $a,b$ be the neighbors of $u$ other than $v$ and let $c,d$ be the neighbors of $v$ other than $u$.
Let $H=G-\{u,v\}$ and $T=\{a,b,c,d\}$.
Since $G$ is triangle-free, the four vertices of $T$ are distinct and every singleton in $H$ has boundary at least two.
We show that $H$ is connected and bridgeless and that every $2$-edge-cut separating two sets of order at least two splits $T$ into two pairs.
Let $X,Y$ partition $V(H)$ with $|X|,|Y|\ge2$.
The essential $4$-edge-connectivity of $G$ gives $d_G(X),d_G(Y)\ge4$.
Exactly one edge joins each vertex of $T$ to $\{u,v\}$, so $2d_H(X)+4=d_G(X)+d_G(Y)\ge8$.
Thus $d_H(X)\ge2$, and equality forces $d_G(X)=d_G(Y)=4$ and hence $|X\cap T|=|Y\cap T|=2$.

Let $D_1=\{ua,vc\}$ and $D_2=\{ub,vd\}$.
Unless both reductions are simple and $3$-edge-connected, $H$ has a $2$-edge-cut separating $\{a,c\}$ from $\{b,d\}$.
By symmetry it suffices to consider the $D_1$-reduction.
We obtain it from $H$ by adding an edge $bd$ and suppressing $a,c$.
The added edge replaces the path $buvd$, and suppressing $a,c$ creates at most two further shortcuts.
By Lemma~\ref{lem:subcubic-core}, the reduction is a connected bridgeless loopless cubic multigraph of order $n-4\ge4$.
If it is not simple or not $3$-edge-connected, it therefore has a $2$-edge-cut with at least two vertices in each component.
In the subdivision $H+bd$, we delete one edge from each of the two paths corresponding to the cut edges.
This leaves two components, each retaining at least two vertices from its part of the original cut.
If $b,d$ were in different parts, only one edge of $H$ would join the two parts.
This would be a bridge of $H$.
Thus the same two edges form a cut of $H$ with $b,d$ in one part.
Since each part contains two vertices of $T$, the other contains $a,c$.
Interchanging $c$ and $d$ gives the matchings $\{ua,vd\}$ and $\{ub,vc\}$.
If either reduction is not simple or not $3$-edge-connected, the same argument gives a $2$-edge-cut of $H$ separating $\{a,d\}$ from $\{b,c\}$.

We show that $n=6$ whenever $H$ has both cuts.
The two cuts partition $V(H)$ into four sets with exactly one vertex of $T$ in each.
Every edge joining two of these sets belongs to at least one of the cuts, so there are at most four such edges.
Each is counted twice in the sum of the four boundary sizes, so this sum is at most eight.
Since $H$ is connected and bridgeless, each boundary has size at least two and hence exactly two.
A set of order at least two would then contain two vertices of $T$, so all four sets are singletons.
This gives $n=|V(H)|+2=6$, contrary to $n\ge8$.
Hence one of the two partitions of the edges adjacent to $uv$ has the required properties.
\end{proof}

Legault~\cite{Legault17} showed that one can choose a random $2$-edge-connected spanning subgraph of any $3$-edge-connected cubic graph so that each edge is present with probability $\frac{7}{9}$.
The edges outside this subgraph form a $2$-removable matching by Lemma~\ref{lem:subcubic-core}.

\begin{lemma}[\cite{Legault17}]\label{lem:uniform-marginals}
Let $G$ be a $3$-edge-connected cubic graph.
Then $G$ has a probability distribution on $2$-removable matchings in which each edge is selected with probability $\frac{2}{9}$.
\end{lemma}

\begin{lemma}\label{lem:averaging}
Let $G$ be a cubic multigraph of order $n$ and $F\subseteq E(G)$.
Suppose that $(G,F)$ has a reduction $(H,P)$ of depth $r$ with $|P|\le p$, where $H$ is simple and $3$-edge-connected.
Then $G$ has an $F$-admissible matching of size at least $\ceil{\frac{n}{3}+\frac{3r-2p}{9}}$.
\end{lemma}
\begin{proof}
Let $N$ be a random matching of $H$ chosen as in Lemma~\ref{lem:uniform-marginals}.
The matching $N\setminus P$ is $P$-admissible since restoring edges to $H-N$ preserves $2$-connectivity.
Each unprotected edge belongs to $N\setminus P$ with probability $\frac{2}{9}$, so the expected size of this matching is $\frac{2}{9}(|E(H)|-|P|)$.
Since $|E(H)|=\frac{3(n-2r)}{2}$ and $|P|\le p$, some such matching has size at least $\frac{n-2r}{3}-\frac{2p}{9}$.
Lifting this matching adds $r$ edges, and rounding up gives the bound.
\end{proof}

For $F=\{f\}$, the bound in Lemma~\ref{lem:averaging} is at least $\ceil{\frac{n+2}{3}}$ if
\begin{equation}\label{eq:target}
3r-2p\ge-2,\ 1,\ 4\quad\text{when } n\equiv4,\ 0,\ 2\pmod6,\text{ respectively}.
\end{equation}

\subsection{Choosing two edges for reduction}\label{subsec:protected-reductions}

Let $S$ be an essential $3$-edge-cut of a $3$-edge-connected cubic graph $G$ and let $C$ be a component of $G-S$.
The \emph{capped graph} of $C$ is obtained from $C$ by adding a new vertex $z$ and an edge $zx$ for each edge $xy\in S$ with $x\in V(C)$.
We call $z$ its \emph{cap vertex} and the three added edges its \emph{cap edges}.
The cap edge $zx$ corresponds to the cut edge $xy$.
Every cut of the capped graph corresponds to a cut of $G$.
Thus the capped graph is $3$-edge-connected and hence simple.

\begin{figure}[htbp]
\centering
\begin{tikzpicture}[
ordinary/.style={draw=black!70,line width=0.7pt},
deleted/.style={draw=black,densely dashed,line width=0.9pt},
protected/.style={draw=black,line width=1.4pt},
vertex/.style={circle,fill=black,inner sep=1.3pt},
suppressed/.style={circle,draw=black,fill=white,line width=0.65pt,inner sep=1.5pt},
every node/.style={font=\small}
]
\node at (2.8,1.04) {(a) Use $xa$};
\draw[protected] (0,0)--(1.10,0);
\draw[ordinary] (1.10,0)--(2.08,0)--(3.19,0);
\draw[deleted] (1.10,0)--(1.10,-0.58) (2.08,0)--(2.08,0.58);
\node[suppressed,label=above:$x$] at (1.10,0) {};
\node[suppressed,label=below:$a$] at (2.08,0) {};
\node[suppressed] at (1.10,-0.58) {};
\node[suppressed] at (2.08,0.58) {};
\node[vertex,label=below:$y$] at (0,0) {};
\node[vertex,label=below:$c$] at (3.19,0) {};

\begin{scope}[xshift=7.5cm]
\node at (2.8,1.04) {(b) Use $ab$};
\draw[protected] (0,0)--(1.10,0);
\draw[ordinary] (1.10,0)--(3.19,0) (1.10,-0.57)--(2.08,-0.57);
\draw[deleted] (1.10,0)--(1.10,-0.57) (2.08,-0.57)--(2.70,-0.57);
\node[suppressed,label=above:$x$] at (1.10,0) {};
\node[suppressed,label=below:$a$] at (1.10,-0.57) {};
\node[suppressed,label=below:$b$] at (2.08,-0.57) {};
\node[suppressed] at (2.70,-0.57) {};
\node[vertex,label=below:$y$] at (0,0) {};
\node[vertex,label=below:$c$] at (3.19,0) {};
\end{scope}

\foreach \shift in {0,7.5}{
  \begin{scope}[xshift=\shift cm]
  \draw[->] (3.49,0)--(4.15,0);
  \draw[protected] (4.47,0)--(5.66,0);
  \node[vertex,label=below:$y$] at (4.47,0) {};
  \node[vertex,label=below:$c$] at (5.66,0) {};
  \end{scope}
}
\end{tikzpicture}
\caption{The choices (a) and (b) in the proof of Lemma~\ref{lem:two-protected-reduction}.
Dashed edges are deleted and open vertices are suppressed.
Thick lines mark the protected edge $xy$ and the shortcut $yc$ that replaces the path containing $xy$.}
\label{fig:local-reduction}
\end{figure}
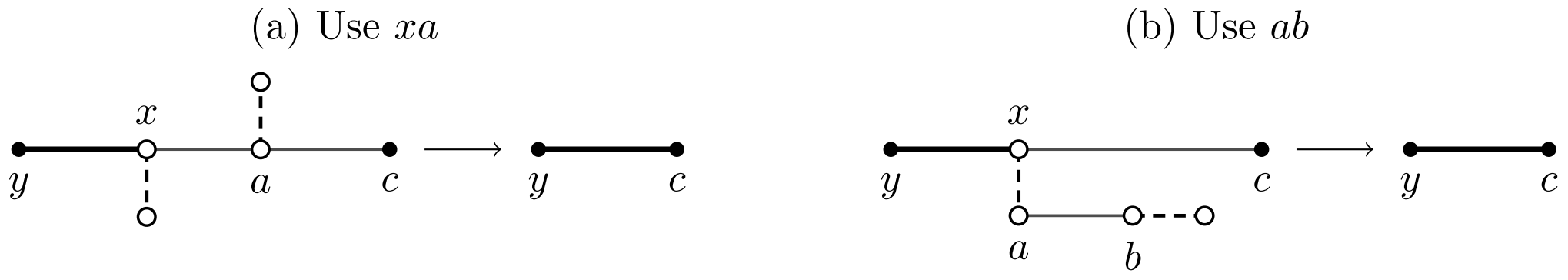

\begin{lemma}\label{lem:two-protected-reduction}
Let $H$ be a simple $3$-edge-connected cubic graph and let $P\subseteq E(H)$ be nonempty.
Suppose that one of the following holds.
\begin{enumerate}
\item[(i)] $|P|\le5$, and $H$ is essentially $4$-edge-connected of order at least eight with at least two $P$-free vertices.
\item[(ii)] $H$ has an essential $3$-edge-cut $S$ and a component $C$ of $H-S$ with $|V(C)|\ge5$ and $1\le|P\cap E(C)|\le2$.
Moreover, $V(C)$ is inclusion-minimal among the vertex sets of components of $H-S'$ over all essential $3$-edge-cuts $S'$ of $H$.
\end{enumerate}
Then $H$ has a matching $D$ of size two avoiding $P$ such that the $D$-reduction is simple and $3$-edge-connected.
It has at most three shortcuts, and at least one of them replaces a path containing an edge of $P$.
\end{lemma}
\begin{proof}
If $D$ avoids the protected edges and an edge of $D$ shares an end $x$ with a protected edge $e$, then suppressing $x$ places $e$ on a path replaced by a shortcut.
We first describe two ways to choose such a matching $D$ in an essentially $4$-edge-connected cubic graph $H'$ of order at least eight with protected set $P'$.
Here $H'=H$ in (i) and $H'$ is the capped graph of $C$ in (ii).
Let $x$ be incident with a protected edge and suppose that $x$ has a $P'$-free neighbor $a$.
\begin{enumerate}
\item[(a)] If $x$ has an unprotected edge $e\ne xa$, we apply Lemma~\ref{lem:opposite-pairs} to $xa$ and take the matching $D$ containing $e$.
\item[(b)] If $a$ has a $P'$-free neighbor $b$, we apply Lemma~\ref{lem:opposite-pairs} to $ab$ and take the matching $D$ containing $ax$.
\end{enumerate}
The specified edge of $D$ is unprotected, and the other is incident with the $P'$-free vertex $a$ in (a) or $b$ in (b).
Thus $D$ avoids $P'$, and every protected edge at $x$ lies on a path replaced by a shortcut when $x$ is suppressed.
Lemma~\ref{lem:opposite-pairs} gives a simple $3$-edge-connected reduction with at most three shortcuts.
See Figure~\ref{fig:local-reduction} for an illustration.

We first consider (i) with $H'=H$ and $P'=P$.
Let $U$ be the set of $P$-free vertices.
If $H[U]$ has a nontrivial component, some vertex of that component has neighbors both in $U$ and outside $U$.
Then (b) applies.
Otherwise $U$ is independent and $3|U|\ge6$ edges leave $U$.
At most $|P|\le5$ vertices meet two or more protected edges since each accounts for at least two of the $2|P|$ ends.
Each such vertex has at most one neighbor in $U$.
Thus some $a\in U$ has a neighbor $x$ incident with exactly one protected edge.
Case (a) applies to $xa$.

Suppose that $H$ has the cut $S$ in (ii).
Let $H'$ be the capped graph of $C$ with cap vertex $z$.
An essential $3$-edge-cut of $H'$ would separate from $z$ a proper subset of $V(C)$ of order at least two.
The corresponding cut in $H$ would separate the same set, contradicting the minimality of $V(C)$.
Thus $H'$ is essentially $4$-edge-connected.
It is triangle-free since $|V(H')|=|V(C)|+1\ge6$.
To keep $D$ inside $C$, let $P'$ consist of the three cap edges together with $P\cap E(C)$.

If $H'$ has order six, then $H'=K_{3,3}$.
At least four of the six edges of $C\cong K_{2,3}$ are unprotected, so two of them form a matching $D$.
Both vertices in the part of size two are suppressed, so every edge of $P\cap E(C)$ has a suppressed end.
The $D$-reduction of the capped graph $H'$ has three parallel edges, two of which are shortcuts.

Suppose now that $H'$ has order at least eight.
If an edge $f\in P\cap E(C)$ meets at most one other edge of $P'$, Lemma~\ref{lem:opposite-pairs} applied to $f$ gives two edge-disjoint matchings.
At least one avoids $P'$, and its reduction has a shortcut whose path contains $f$.
It remains to consider the case in which each edge of $P\cap E(C)$ meets at least two other edges of $P'$.
Since $H'$ is triangle-free, an edge of $C$ can meet at most one cap edge.
Thus $P\cap E(C)$ consists of two edges with a common end.
Each meets exactly one cap edge.

Let $R$ be obtained from $H'$ by deleting $z$ and its three neighbors.
An isolated vertex of $R$ would have the same three neighbors as $z$, giving a $K_{2,3}$ with three edges leaving it.
These edges would form an essential $3$-edge-cut since $H'$ has order at least eight.
If the shared end of the two protected edges is adjacent to $z$, their other ends are the only vertices of $R$ incident with protected edges.
They cannot be adjacent because $H'$ is triangle-free.
Hence we may take either of them as $x$ and choose a $P'$-free neighbor $a$ of $x$ in $R$, so (a) applies.
If the shared end lies in $R$, we take it as $x$ and choose a neighbor $a$ of $x$ in $R$.
Then $x$ is the only vertex of $R$ incident with a protected edge, so $a$ is $P'$-free.
Since $H'$ is triangle-free, $a$ is adjacent to neither of the two neighbors of $z$ joined to $x$ by protected edges.
Thus at most one neighbor of $a$ lies outside $R$, leaving a $P'$-free neighbor $b\ne x$ in $R$ for (b).

In every case under (ii), $D$ lies in $C$ and avoids $P$.
To obtain the $D$-reduction of $H$, join the $D$-reduction of $H'$ to the capped graph of the other component of $H-S$ along corresponding cap edges.
On a path ending at $z$, rejoining replaces its cap edge by the corresponding edge of $S$.
Thus there are still at most three shortcuts, and one replaces a path containing an edge of $P\cap E(C)$.

The $D$-reduction of $H'$ and the capped graph of the other component are both $3$-edge-connected.
If a cut of the rejoined graph splits both pieces, consider its two nonempty parts within either piece.
Their boundary sizes in the corresponding capped graph sum to at least six.
The sum counts the three cap edges once and each internal edge crossing the cut twice, so the cut contains at least two internal edges from each piece.
If a whole piece lies in one part, replacing it by the cap vertex in the other capped graph preserves the size of the cut.
The cut therefore has size at least three in this case as well.
The $D$-reduction of $H$ is $3$-edge-connected and hence simple since its order is $|V(H)|-4\ge4$.
\end{proof}

\subsection{A lower bound for admissible matchings}\label{subsec:proof-two}

We first treat essentially $4$-edge-connected graphs with a single protected edge.

\begin{lemma}\label{lem:one-protected}
Let $G$ be an essentially $4$-edge-connected cubic graph of order $n\ge8$ and let $f\in E(G)$.
Then $G$ has an $\{f\}$-admissible matching of size at least $\ceil{\frac{n+2}{3}}$.
\end{lemma}
\begin{proof}
For $n=8$ the edges outside a Hamilton cycle through $f$ form the required matching by Lemma~\ref{lem:small-hamiltonian}.
Assume $n\ge10$.
By Lemma~\ref{lem:averaging}, it suffices to find a reduction $(H,P)$ of $(G,\{f\})$ of depth $r$ such that $H$ is simple and $3$-edge-connected and $r,p=|P|$ satisfy~\eqref{eq:target}.

We first apply Lemma~\ref{lem:opposite-pairs} to $f$ and reduce by one of the two pairs.
One of the shortcuts replaces a path containing $f$, so Observation~\ref{obs:pair-lift} gives a reduction $(H_1,P_1)$ of depth two.
The set $P_1$ consists of at most three shortcuts and every unprotected edge of $H_1$ is an edge of $G$.
This suffices for $n\equiv4\pmod6$ since $3\cdot2-2|P_1|\ge0$.
We may therefore assume that $n\ge12$ and hence $|V(H_1)|\ge8$.

Let $(H,P)$ be a reduction of $(G,\{f\})$ of depth $r$ obtained by deleting pairs of edges and suppressing their ends.
Then $V(H)\subseteq V(G)$.
Suppose that $H$ is simple and $3$-edge-connected with $1\le|P|\le5$ and $H-P\subseteq G$.
By Observation~\ref{obs:pair-lift}, each pair supplied by Lemma~\ref{lem:two-protected-reduction} yields a reduction of depth $r+2$.
The reduction creates at most three shortcuts and one replaces a path containing an edge of $P$.
Protecting the shortcuts and the remaining edges of $P$ therefore leaves at most $|P|+2$ protected edges and every unprotected edge still belongs to $G$.

A reduction may create an essential $3$-edge-cut even though $G$ has none.
If $H$ has no such cut and $|V(H)|\ge\max\{8,2|P|+2\}$, then at least two vertices are $P$-free and Lemma~\ref{lem:two-protected-reduction}(i) supplies a pair.

Suppose instead that $H$ has an essential $3$-edge-cut $S$, and let $C_1,C_2$ be the components of $H-S$.
For each $i$ let $X_i\subseteq V(C_i)$ be inclusion-minimal subject to $|X_i|\ge2$ and $d_H(X_i)=3$.
Each component of $H[X_i]$ or $H-X_i$ has boundary at least three in $H$.
Since $d_H(X_i)=3$, both graphs are connected and the edges leaving $X_i$ form an essential $3$-edge-cut.
If $H[X_i]$ has no protected edge, then $E(H[X_i])\subseteq E(G[X_i])$ since $H-P\subseteq G$.
Since $G$ and $H$ are cubic, $d_G(X_i)=3|X_i|-2|E(G[X_i])|\le d_H(X_i)=3$, contrary to the essential $4$-edge-connectivity of $G$.
Thus each $H[X_i]$ has a protected edge.
Since $X_1$ and $X_2$ are disjoint and $|P|\le5$, we can choose $X\in\{X_1,X_2\}$ such that $H[X]$ has at most two protected edges.
Both choices work if $|P|\le3$.
The identity $3|X|=2|E(H[X])|+3$ shows that the order of $X$ is odd.
If $|X|\ge5$, the minimality of $X$ allows us to choose a pair by Lemma~\ref{lem:two-protected-reduction}(ii).

It remains to consider $|X|=3$.
In this case $H[X]$ is a triangle $T$.
Contract $T$ to obtain $H/T$.
Every cut of $H/T$ is a cut of $H$, so $H/T$ is $3$-edge-connected.
This cubic graph has at least four vertices and is therefore simple.
Keep the edges of $P\setminus E(T)$ protected.
For each protected edge of $T$, protect the edge of $\delta_H(X)$ at the opposite vertex.

Let $N$ be an admissible matching of $H/T$ for this set.
If $N$ contains an edge of $\delta_H(X)$, take the edge $e$ of $T$ opposite its end in $T$.
This edge is unprotected by construction.
Otherwise take any edge $e\in E(T)\setminus P$, which exists since $T$ has at most two protected edges.
Then $N\cup\{e\}$ is a matching of $H$ avoiding $P$.
Its complement is connected and bridgeless since it is obtained from $(H/T)-N$ by subdividing the two cut edges at the ends of $e$.
This gives a reduction of depth $r+1$ with at most $|P|$ protected edges.

We apply this argument first to $H_1$, where $|V(H_1)|\ge8$ and $|P_1|\le3$.
If $H_1$ has no essential $3$-edge-cut, its order is large enough to reduce by a pair.
If it has such a cut, either $X_i$ may be chosen, so we can reduce by a pair whenever one of the two sets has order at least five.
If both sets induce triangles, each contains at most two protected edges and contracting the first leaves the protected edges inside the second unchanged.
Contracting both gives a reduction of depth four with at most three protected edges, as required by~\eqref{eq:target}.

When we reduce $H_1$ by a pair, we obtain a reduction $(H_2,P_2)$ of depth four with $|P_2|\le5$ and $H_2-P_2\subseteq G$.
Since $12-2|P_2|\ge2$, this satisfies~\eqref{eq:target} unless $n\equiv2\pmod6$ and $|P_2|=5$.

In the remaining case $|V(H_2)|=n-8$ is a positive multiple of six.
If $H_2$ has an essential $3$-edge-cut, we can again reduce by a pair or contract a triangle.
If $H_2$ has no such cut and has order at least twelve, Lemma~\ref{lem:two-protected-reduction}(i) supplies a pair since $|P_2|=5$.
A triangle gives depth five with at most five protected edges while a pair gives depth six with at most seven protected edges.
In both cases $3r-2p\ge4$.
It remains to consider the case where $H_2$ is essentially $4$-edge-connected of order six.
Then $n=14$ and $H_2$ is isomorphic to $K_{3,3}$.
The four edges of $H_2$ left unprotected by $P_2$ include two disjoint edges.
These two edges extend to a perfect matching whose complement is a Hamilton cycle, so they form a $P_2$-admissible matching.
This yields an $\{f\}$-admissible matching of $G$ of size $2+4=6=\ceil{\frac{n+2}{3}}$.
\end{proof}

\begin{lemma}\label{lem:protected-profile}
Let $G$ be a connected bridgeless loopless cubic multigraph of order $n$ and let $\varnothing\ne F\subseteq E(G)$ with $G-F$ simple.
Then $G$ has an $F$-admissible matching of size at least $\ceil{\frac{n+4-2|F|}{3}}$.
\end{lemma}
\begin{proof}
We use induction on $n$.
For $n=2$ the graph $G$ consists of three parallel edges.
The simplicity of $G-F$ gives $|F|\ge2$.
The edge outside $F$ is $F$-admissible if $|F|=2$ and the empty matching is $F$-admissible if $|F|=3$.

Suppose that a $2$-edge-cut $S$ separates $G$ into components $C_1$ and $C_2$.
The two edges of $S$ have distinct ends in each $C_i$ since otherwise the third edge at their common end would be a bridge.
For each $i$ let $G_i$ be the cubic multigraph obtained from $C_i$ by adding an edge $e_i$ joining these two ends.
Every cycle of $G$ crossing $S$ meets $C_i$ in a path that forms a cycle of $G_i$ together with $e_i$.
Thus $G_i$ is connected and bridgeless.
In $G_i$ we protect $e_i$ and the edges of $F\cap E(C_i)$.
Since the unprotected edges form a subgraph of $G-F$, the induction hypothesis gives an admissible matching $M_i$ of $G_i$.
The graph $G_i-M_i$ remains connected after deleting $e_i$ because it is bridgeless.
Every cycle of $G_i-M_i$ through $e_i$ can be rerouted through $S$ and the other component.
Hence $M_1\cup M_2$ is $F$-admissible.
The graphs $G_1$ and $G_2$ together have $n$ vertices and at most $|F|+2$ protected edges.
Thus $3(|M_1|+|M_2|)\ge n+8-2(|F|+2)=n+4-2|F|$.

We may now assume that $G$ is $3$-edge-connected and hence simple.
Suppose that $G$ has an essential $3$-edge-cut $S$.
Let $C_1,C_2$ be the components of $G-S$ and $G_1,G_2$ their capped graphs.
We choose the indices so that $F$ contains an edge of $C_1$ or an edge of $S$.
In $G_1$ we protect the edges of $F\cap E(C_1)$ and the cap edges corresponding to edges of $F\cap S$.
The induction hypothesis gives an admissible matching $M_1$ of $G_1$ for this nonempty set.

We next find a matching of $G_2$ that selects the cap edges corresponding to the same edges of $S$ as $M_1$.
If $M_1$ contains no cap edge, take $H=G_2$ and protect its three cap edges.
If $M_1$ contains a cap edge corresponding to $s\in S$, let $e$ be the cap edge of $G_2$ corresponding to $s$.
Suppress the ends of $e$ in $G_2-e$ to obtain $H$ and protect the two resulting shortcuts.
The graph $G_2-e$ is connected and bridgeless since $G_2$ is $3$-edge-connected.
Lemma~\ref{lem:subcubic-core} then ensures that $H$ is connected, bridgeless, and loopless.
In both cases protect the edges of $F\cap E(C_2)$ that remain in $H$.
Its protected set is nonempty and its unprotected edges form a simple graph, so the induction hypothesis gives an admissible matching $N$ of $H$.
Let $M_2=N$ if $H=G_2$ and $M_2=N\cup\{e\}$ otherwise.
In the latter case $N$ avoids both shortcuts, so $M_2$ is a matching and $G_2-M_2$ is a subdivision of $H-N$.

Replace any cap edge of $M_1$ by the corresponding edge of $S$ and then add the edges of $N$.
By the choices of $M_1$ and $M_2$, the resulting set $M$ is a matching avoiding $F$ and has size $|M_1|+|N|$.
Lemma~\ref{lem:subcubic-core} shows that each $G_i-M_i$ remains connected after deleting its cap vertex.
At least two edges of $S$ remain in $G-M$ and each of them lies on a cycle with another one.
Every cycle of $G_i-M_i$ through its cap vertex can be rerouted through the other component.
Thus $G-M$ is connected and bridgeless.

If $H=G_2$, then $G_1$ and $H$ together have $n+2$ vertices and at most $|F|+3$ protected edges.
Otherwise suppression leaves $n$ vertices in total and protecting two shortcuts in place of three cap edges gives at most $|F|+2$ protected edges.
In both cases induction gives $3|M|\ge n+4-2|F|$.

Suppose now that $G$ is essentially $4$-edge-connected.
If $|F|\ge3$, Lemma~\ref{lem:averaging} with $r=0$ and $p=|F|$ suffices since $\frac{n}{3}-\frac{2|F|}{9}\ge\frac{n+4-2|F|}{3}$.
Suppose that $|F|\le2$.
If $n\le6$, then $G$ is $K_4$ or $K_{3,3}$.
Both graphs have three edge-disjoint perfect matchings with Hamiltonian complements.
At least one of the three matchings avoids $F$.
If $n\ge8$ and $F=\{f\}$, then Lemma~\ref{lem:one-protected} gives the required matching.
It remains to consider the case $n\ge8$ and $|F|=2$.
We apply Lemma~\ref{lem:opposite-pairs} to one edge of $F$ and choose a pair avoiding the other.
Since the first edge lies on a path replaced by a shortcut, Observation~\ref{obs:pair-lift} gives a reduction of depth two with at most three shortcuts and at most one other protected edge.
Thus Lemma~\ref{lem:averaging} gives an $F$-admissible matching of size at least $\ceil{\frac{n}{3}-\frac{2}{9}}=\ceil{\frac{n}{3}}$.
\end{proof}

\begin{proof}[Proof of Theorem~\ref{thm:main} for $k=2$ and Corollary~\ref{cor:2ec}]
Lemma~\ref{lem:protected-profile} with $F=\{f\}$ gives an $\{f\}$-admissible matching $M$ of $G$ of size at least $\ceil{\frac{n+2}{3}}$.
The graph $G-M$ is $2$-connected by Lemma~\ref{lem:subcubic-core}, so $M$ is $2$-removable.
The graph $G-M$ is also a $2$-edge-connected spanning subgraph containing $f$ with $\frac{3n}{2}-|M|\le\floor{\frac{7n-4}{6}}$ edges.
Conversely, let $H$ be a $2$-edge-connected spanning subgraph of $G$ containing $f$.
Since $G$ is cubic and $H$ has minimum degree at least two, $E(G)\setminus E(H)$ is a matching avoiding $f$.
This matching is $2$-removable because $H$ is $2$-connected by Lemma~\ref{lem:subcubic-core}.
Its size is at least $\ceil{\frac{n+2}{3}}$ if $H$ has at most $\floor{\frac{7n-4}{6}}$ edges.
\end{proof}

\section{Concluding remark}\label{sec:concluding}

Our main theorem gives a lower bound on the size of a $k$-removable matching in a $k$-connected cubic graph.
Can we guarantee a larger matching if the connectivity of the graph is greater than $k$?

Lemma~\ref{lem:leaf-bound} and Observation~\ref{obs:tree-matching} give a removable matching of size at least $\frac{59n}{170}+1$ in every $2$-connected cubic graph of order $n\ge14$.
Discarding a prescribed edge $f$ if necessary leaves at least $\frac{59n}{170}$ edges.
Choose $G$ and $f$ as in Proposition~\ref{prop:two-sharp} with $n\ge14$.
The largest $2$-removable matching avoiding $f$ has size $\ceil{\frac{n+2}{3}}$.
Thus the two maxima differ by at least $\frac{59n}{170}-\ceil{\frac{n+2}{3}}$, a lower bound asymptotic to $\frac{7n}{510}$.

Goedgebeur et al.~\cite{GoedgebeurEtAl19} conjectured that every $3$-connected cubic graph of order $n\ge10$ has a spanning tree with at most $\ceil{\frac{n}{16}+\frac{1}{2}}$ leaves. % Conjecture 3.4 and the family following it in arXiv:1806.04451v1, pp. 5--6.
Let $\ell$ be the minimum number of leaves in a spanning tree of a non-Hamiltonian cubic graph $G$ of order $n$.
For an edge $f$ of a spanning tree with $\ell$ leaves, Proposition~\ref{prop:prescribed-leaves} gives a removable matching of size $\frac{n}{2}+1-\ell$.
Conversely, every removable matching $M$ avoids some edge $f$, and every spanning tree containing $f$ has at least $\ell$ leaves.
The same proposition then gives $|M|\le\frac{n}{2}+1-\ell$.
A Hamiltonian cubic graph has a removable perfect matching.
The conjecture is therefore equivalent to an affirmative answer to the following question.

\begin{problem}\label{prob:three-connected-removable}
Does every $3$-connected cubic graph of order $n\ge10$ have a removable matching of size at least $\floor{\frac{7n}{16}+\frac{1}{2}}$?
\end{problem}

Goedgebeur et al.~\cite{GoedgebeurEtAl19} used an infinite family of graphs constructed by Wiener~\cite{Wiener17} to show that their conjectured leaf bound would be best possible.

The extremal examples for $k=2$ in Proposition~\ref{prop:two-sharp} have $2$-edge-cuts for $n\ge14$.
This leads to the following question.

\begin{problem}\label{prob:three-connected}
Does there exist $\varepsilon>0$ such that every sufficiently large $3$-connected cubic graph of order $n$ has a $2$-removable matching of size at least $(\frac{1}{3}+\varepsilon)n$?
\end{problem}

\medskip
\noindent\textbf{Declaration of generative AI use.}
We first proved the bound for $k=1$ without prescribing an edge and constructed the extremal examples for both values of $k$.
The inductive step for $k=2$ required us to find a matching avoiding a prescribed edge.
We used OpenAI's GPT Astra to help develop this inductive argument and refine the exposition.
Our original proof for $k=1$ extended directly to matchings avoiding a prescribed edge.
We independently verified the proofs and take full responsibility for the manuscript.


\begin{thebibliography}{99}
\bibitem{BoydFuSun16}
S.~Boyd, Y.~Fu, and Y.~Sun, \emph{A $5/4$-approximation for subcubic 2EC using circulations and obliged edges}, Discrete Appl. Math. \textbf{209} (2016), 48--58. \href{https://doi.org/10.1016/j.dam.2015.10.014}{doi:10.1016/j.dam.2015.10.014}.

\bibitem{BoydIwataTakazawa13}
S.~Boyd, S.~Iwata, and K.~Takazawa, \emph{Finding $2$-factors closer to TSP tours in cubic graphs}, SIAM J.~Discrete Math. \textbf{27} (2013), 918--939. \href{https://doi.org/10.1137/110843514}{doi:10.1137/110843514}.

\bibitem{ChuHalin26}
H.~Chu, \emph{A sharp extension of Halin's removable-edge theorem to matchings}, \href{https://arxiv.org/abs/2608.09394}{arXiv:2608.09394}.

\bibitem{ZoeramYaqubi17}
H.~Ghasemian Zoeram and D.~Yaqubi, \emph{Spanning $k$-ended trees of $3$-regular connected graphs}, Electron. J.~Graph Theory Appl. \textbf{5} (2017), 207--211. \href{https://doi.org/10.5614/ejgta.2017.5.2.4}{doi:10.5614/ejgta.2017.5.2.4}.

\bibitem{GoedgebeurEtAl19}
J.~Goedgebeur, K.~Ozeki, N.~Van Cleemput, and G.~Wiener, \emph{On the minimum leaf number of cubic graphs}, Discrete Math. \textbf{342} (2019), 3000--3005. \href{https://doi.org/10.1016/j.disc.2019.06.005}{doi:10.1016/j.disc.2019.06.005}.

\bibitem{Halin69}
R.~Halin, \emph{A theorem on $n$-connected graphs}, J.~Combin. Theory \textbf{7} (1969), 150--154.

\bibitem{HwangKim26}
J.~Hwang and R.~Kim, \emph{Removable matchings in $2$-connected graphs}, \href{https://arxiv.org/abs/2609.06918v2}{arXiv:2609.06918v2}.

\bibitem{Legault17}
P.~Legault, \emph{An upper bound of $\frac{7}{6}n$ for the minimum size 2EC on cubic $3$-edge connected graphs}, \href{https://arxiv.org/abs/1706.01609v1}{arXiv:1706.01609v1}.

\bibitem{LiZhouFujitaMao26}
H.~Li, M.~Zhou, S.~Fujita, and Y.~Mao, \emph{From Halin's edge removability to matching removability in $k$-connected graphs}, \href{https://arxiv.org/abs/2605.24035}{arXiv:2605.24035}.

\bibitem{SalamonWiener08}
G.~Salamon and G.~Wiener, \emph{On finding spanning trees with few leaves}, Inform. Process. Lett. \textbf{105} (2008), 164--169. \href{https://doi.org/10.1016/j.ipl.2007.08.030}{doi:10.1016/j.ipl.2007.08.030}.

\bibitem{Sun13}
Y.~Sun, \emph{Theoretical and experimental studies on the minimum size $2$-edge-connected spanning subgraph problem}, Master's thesis, University of Ottawa, 2013.

\bibitem{Takazawa16}
K.~Takazawa, \emph{A $7/6$-approximation algorithm for the minimum $2$-edge connected subgraph problem in bipartite cubic graphs}, Inform. Process. Lett. \textbf{116} (2016), 550--553. \href{https://doi.org/10.1016/j.ipl.2016.04.011}{doi:10.1016/j.ipl.2016.04.011}.
\bibitem{Wiener17}
G.~Wiener, \emph{Leaf-critical and leaf-stable graphs}, J.~Graph Theory \textbf{84} (2017), 443--459. \href{https://doi.org/10.1002/jgt.22034}{doi:10.1002/jgt.22034}.
\end{thebibliography}
\end{document}